\documentclass{article}
\usepackage{cmap}
\usepackage{amsthm}
\usepackage[cp1251]{inputenc}
\usepackage[T2A]{fontenc}
\usepackage[english]{babel}
\usepackage{amsfonts}
\usepackage{amssymb}
\usepackage{amsmath}
\usepackage{color}
\usepackage{hyperref}
\usepackage[numbers,sort&compress]{natbib}
\usepackage{thmtools,thm-restate}
\usepackage[left=4cm,right=4cm, top=4cm,bottom=4cm]{geometry}
\newtheorem{lemma}{Lemma}

\newtheorem*{prop*}{Proposition}
\newtheorem{coroll}{Corollary}

\newtheorem*{theorem*}{Theorem}

\theoremstyle{remark}

\newtheorem*{example}{Example}
\newcommand{\Fix}{\operatorname{Fix}}

\let\tilde\widetilde
\let\hat\widehat

\begin{document}

\title{Groups which do not remain metabelian under solving some unimodular equations\footnote{
This work was supported by
the Russian Science Foundation, 
project no. 22-11-00075}}
\author{Mikhail A. Mikheenko
\\{\small
Faculty of Mechanics and Mathematics
of Lomonosov Moscow State University
}
\\
{\normalsize mamikheenko@yandex.ru}
}
\date{}
\maketitle

\begin{abstract}
In this paper we take some steps to the classification of metabelian groups,
over which there exist unimodular equations that have no solutions in any larger metabelian group.
We present sufficient conditions for both existence and non-existence of such equation.
Under some conditions on a metabelian group we give a criterion which says
whether or not there is a unimodular equation
over said group, after solving which said group
is guaranteed to become non-metabelian.
\end{abstract}

\section{Introduction}

In this text we call a group $G$ an extension of $A$ by $B$
if $G$ contains a normal subgroup
$A \triangleleft G$ such that $G/A \cong B$.
A Cartesian (or unrestricted) wreath product $A \bar \wr B$ is a semidirect product
$A^B \leftthreetimes B$, where $A^B$ is a Cartesian (or unrestricted direct) product of
$|B|$ isomorphic copies of $A$, with the following action of $B$
on the elements $(a_b) \in A^B$:
$$
\tilde b^{-1} (a_b)_{b \in B} \tilde b = (a_b)_{b \tilde b \in B} = (a_{b \tilde b^{-1}})_{b \in B}.
$$
We use the notation $a^{nb} = b^{-1} a^n b$
for elements $a$ and $b$ of some group and integer number $n$,
in particular, $a^b = b^{-1} a b$.
We denote by $\langle g \rangle_n$ the cyclic group of order
$n$ with the generating element $g$.
The residue ring modulo $n$ (along with its additive group)
is denoted by $\mathbb Z_n$. In particular, $\mathbb Z_p$ for a prime number $p$
denotes field of order $p$ (or its additive group).

The present article is devoted to equations over groups.
An equation $w(x) = 1$ with coefficients from a group $G$
is called
{\it solvable over} $G$
(or just {\it solvable})
if there is a group $\tilde G \supset G$
(called the {\it solution group}),
which contains a solution of the equation $w(x) = 1$.

The study of equations over groups has a long history
but remains of interest even now.
For example, following articles concern equations over groups:
\cite{B80, B84, K06, KP95, M24, Sh67, ABA21, BE18, EH91, EH21, EdJu00, 
GR62, How81, IK00, K93, KM23, KMR24, KT17, G83, Le62, NT22, P08, Sh81, T18, Kr85, M26}.
There is a survey on equations over groups as well, see \cite{Ro12}.

Despite having a wide choice of solution groups,
we can not always solve an equation over a group:
for instance, the equation $x^{-1} g x = 1$ is not solvable if $G \ni g \neq 1$.
A slightly less trivial example of an unsolvable equation is the equation $x^{-1} g x h = 1$, in which
$h,g\in G$ are nontrivial elements of different orders.
Indeed, otherwise the elements of different orders would be conjugate
in the solution group, which is impossible.

Let us note that in these two examples the exponent sum of
$x$ in the equation is $0$. We can exclude trivially unsolvable equations from consideration
by viewing only the equations in which this sum is not equal to $0$.
Such equations are called {\it nonsingular}.

It is known that nonsingular equations are solvable over groups from a broad class, which includes:
\begin{itemize}
\item all finite groups \cite{GR62};
\item all locally indicable groups \cite{How81}
(see also \cite{B80,How82,Sh81,B84}),
that is groups whose every nontrivial finitely generated subgroup admits a surjective homomorphism onto the additive group
$\mathbb Z$;
\item all hyperlinear groups \cite{P08} --- this class, possibly, coincides with the class of all groups.
\end{itemize}

It may be so that any nonsingular equation over any group is solvable ---
it is Howie conjecture \cite{How81} for a single equation,
which is still neither proved nor disproved,
although OpenAI claims to have solved the problem positively
\cite{OpenAI2}.

Among nonsingular equations there are
``exceptionally good'' ones.
An equation $w(x) = 1$ is called
{\it unimodular}
if the exponent sum of $x$ in $w(x)$
equals $\pm 1$.
More is known about them than it is known about general nonsingular equations.
For example, it is yet unknown if the following theorem is true if one
replaces the word ``unimodular'' with ``nonsingular''
(although if Howie conjecture is true, as OpenAI states,
then such replacement is possible).

\begin{theorem*}[\cite{K93}]
Any unimodular equation over a torsion-free group is solvable.
\end{theorem*}

Kervaire-Laudenbach conjecture (1963--1964, see, for example, \cite{LS80})
states that any unimodular equation over any group is solvable.
As well as for Howie conjecture, it remains unknown
whether Kervaire-Laudenbach conjecture is true, at least unless 
OpenAI's proof of the affirmative result \cite{OpenAI1} is verified.

One can look for solutions of an equation $w(x) = 1$ over a group $G$
either in an arbitrary group or in a group
$\tilde G$ similar to the initial group $G$.
For instance, it is natural to look for a solution of an equation over an abelian group
in an abelian group as well.
Let us consider this question.

Any unimodular equation has a form $x = g$ or $x^{-1} = g$
modulo permutations of the variable and coefficients of the equation.
Hence, if we look for a solution of such equation in an abelian group
(therefore, we can assume that the variable commutes with the coefficients),
we can asuume the equation to have the form $x = g$ or $x^{-1} = g$,
and these equations always have a solution in an initial group.
So, we can always find a solution of a unimodular equation over an abelian group
in the same group.

We can consider the same question for nilpotent groups.
In this case we can still find a solution of the equation in the same group,
as the following theorem states.
\begin{theorem*}[\cite{Sh67}, weaker statement]
Let $G$ be a nilpotent group.
Then every unimodular equation over
$G$ has a solution in $G$.
\end{theorem*}

We note that the original statement of the theorem
concerns finite systems of equations
(and there is a notion of nonsingular and unimodular systems of equations as well).
It is important that the system of equations is finite, as for the infinite systems
the statement of the theorem
fails to be true even for abelian groups \cite{M25}.

The case of non-nilpotent solvable groups is trickier:
the answer changes dramatically after moving from nilpotent groups to metabelian ones.

\begin{prop*}[\cite{KMR24}]
There exists a unimodular equation over a metabelian group
which has no solutions in metabelian groups.

Moreover, the group can be chosen either to be finite (of order $42$)
or to be torsion free.
\end{prop*}

This proposition can be extended to solvable groups of any derived length (except $1$).

\begin{theorem*}[\cite{M26}]
For any natural number
$n\geqslant 2$
there is a unimodular equation over a solvable group of derived length
$n$ which has no solutions in solvable groups of the same derived length.
\end{theorem*}
The groups in the last theorem can also be chosen either to be finite or to be torsion free,
which is also stated in \cite{M26}.

Hovewer, there is a wide class of metabelian groups which can be kept metabelian
under solving any unimodular equation.
It was noticed in \cite{M24} that if
$G$ is an extension of an abelian group by
$p'$-torsion-free abelian group, then any unimodular equation over $G$
has a solution in metabelian group as well.
We remind the reader that a {\it $p'$-torsion-free} group is a group
which has no elements of finite order different from powers of the prime number $p$.

The next proposition follows from the observation above.
\begin{prop*}[\cite{M24}]
Any unimodular equation over a metabelian group of order at most $41$
has a solution in a metabelian group.
\end{prop*}

In the present article we study metabelian groups which stop being metabelian under solving certain
unimodular equation, along with metabelian groups which can be kept metabelian under solving any
unimodular equation.

In Section \ref{PositiveCase} we present a condition on a metabelian group which guarantees
that any unimodular equation over said group has a solution in a metabelian group.

\begin{restatable}{thm}{RestateMetabGood}
\label{metabgood}
Let $G$ be an extension of an abelian group $A$ by an abelian group $B$
(for example, for any metabelian group $G$
one can take $A = G'$, $B = G/G'$).
Consider the right $B$-module $A_B$
and view the torsion subgroup $T(B) \subset B$ as the
direct product of its primary components:
$T(B) = \underset{i \in I}{\times} B_{p_i}$.
Denote $H_i : = \underset{\substack{j \in I \\ j \neq i}}{\times} B_{p_j}$

Then if $A_B$ equals
$\sum\limits_{i\in I}
\Fix \left(
H_i
\right) $,
then any unimodular equation over $G$
has a solution in metabelian groups.
\end{restatable}
In the same section, using Theorem \ref{metabgood}, we prove that
every unimodular equation over any group of order $p^2q^2$
has a solution in metabelian groups.

On the other hand, in Section \ref{NegativeCase}
we describe some metabelian groups,
over which there is a unimodular equation
which has no solutions in metabelian groups.
\begin{restatable}{thm}{RestateMetabBad}
\label{metabbad}
Let $G$ be an extension of an abelian group $A$
by an abelian group $B$.
Consider the right $B$-module $A_B$.
Also consider the decomposition of the torsion subgroup $T(B)\subset B$ into its primary components:
$T(B) = \underset{i \in I}{\times} B_{p_i}$.

Then if for some elements
$b_i \in B_i, b_j \in B_j, i \neq j$
module $A_B$ is not equal to
$\Fix(b_i) + \Fix(b_j)$,
then there is a unimodular equation over
$G$ which has no solutions in metabelian groups.

\end{restatable}
In the same section we present some examples of such groups:
\begin{itemize}
\item $\mathbb Z_p \wr \left(
\langle b \rangle_p \times \langle c \rangle_q
\right)$, where $p \neq q$ are prime numbers;
\item $\mathbb Z_{q^2}
\leftthreetimes
\left(
\langle b \rangle_2
\times
\langle c \rangle_q
\right)$, where $q$ is prime, the action of $b$ on $\mathbb Z_{q^2}$
is multiplication by $-1$ and the action of $c$ is multiplication by $q+1$;
\item $\left(
\mathbb Z_q \oplus \mathbb Z_q
\right)
\leftthreetimes
\langle
C_1,C_2
\rangle$, where $p,q$ are prime numbers such that $p \mid (q-1)$,
$C_1 = \begin{pmatrix}
1 & 1 \\
0 & 1
\end{pmatrix}$
and
$C_2 = \begin{pmatrix}
k & 0 \\
0 & k
\end{pmatrix}$ are
matrices over $\mathbb Z_q$
with respective actions on
$\mathbb Z_q \oplus \mathbb Z_q$
and $k$ is a $p$th root of unity in $\mathbb Z_q$.
\end{itemize}

In Section \ref{PartialCriterion} we use the results of the previous two sections to
give a criterion under a certain condition on a group.

\begin{restatable}{thm}{RestateCriterion}
\label{Criterion}
Suppose that $G$ is an extension of an abelian group $A$
by an abelian group $B$,
where the torsion subgroup of $B$ has order
$p^l q^r$, where $p$ and $q$ are distinct primes.
Denote the corresponding components of the torsion subgroup by
$B_p$ and $B_q$.
Then the following conditions are equivalent:

\begin{itemize}
\item Any unimodular equation over $G$
has a solution in metabelian groups.
\item The module $A_B$ is equal to
$\Fix(B_p) + \Fix(B_q)$.
\end{itemize}

\end{restatable}

In Section \ref{ModuleSection} we
introduce the right $B$-module $A_B$ and connect solving equations over an extension of $A$ by $B$
in metabelian groups
and solving equations over the $B$-module $A_B$.

The author thanks the Theoretical Physics and Mathematics Advancement Foundation “BASIS”

\section{Connection between metabelian groups and modules}\label{ModuleSection}

Suppose that $G$ is an extension of an abelian group $A$ by an abelian group $B$.
Consider the right action of $G$ on $A$ by conjugation:
$a \circ g : = g^{-1} a g$.
The subgroup $A\triangleleft G$ acts trivially, hence
the action of $G$ induces an action of the quotient group $G/A = B$ on $A$:
$$
a \circ b := a \circ g_b,
$$
where $g_b$ is any element of the preimage of $b$ under taking the quotient $G \to G/A = B$.
Let us note that $B$ acts on $A$ by automorphisms. So if we adopt the additive notation
on $A$, we get a structure of a right $B$-module on $A$.
We denote this module by $A_B$.
In fact, it is the structure of a module over a the group ring $\mathbb Z B$:
$$
a \circ (b_1 + b_2 + \ldots + b_m) = a \circ b_1 + a \circ b_2 + \ldots + a \circ b_m,
$$
however, we will further refer to $A_B$ as a $B$-module instead of $\mathbb Z B$-module.

An element $a_1^{k_1g_1} a_2^{k_2g_2} \cdot \ldots \cdot a_m^{k_mg_m}$ of the subgroup $A$
corresponds to the element
$$
k_1 a_1 \circ b_1 + \ldots + k_m a_m \circ b_m
$$
of a $B$-module $A_B$,
where $g_i \mapsto b_i$ under the homomorphism $G \to B$.
In particular, the element
$$
a^{k_1g_1} a^{k_2g_2} \cdot \ldots \cdot a^{k_mg_m} \in A
$$
corresponds to
$$
a \circ (k_1 b_1 + \ldots + k_m b_m) \in A_B.
$$

In case of the wreath product $A \bar \wr B$ the module $A^B$
consists of ``sequences'' with $B$ as the indices set:
$(a_b)_{b \in B}$, while $B$ acts on these sequences as follows:
$$
(a_b)_{b \in B} \circ c := c^{-1} \cdot (a_b)_{b \in B}\cdot c = (a_b)_{b c \in B} = (a_{\tilde b c^{-1}})_{\tilde b \in B} = (a_{bc^{-1}})_{b \in B}
$$
for $c \in B$.
An interesting feature of wreath products is that any extension of
$A$ by $B$
can be embedded into the wreath product $A \bar \wr B$ \cite{KK51} (see \cite{Neu67} as well).
Under every such embedding the subgroup $A$ is mapped as follows:
$$
a \mapsto (bab^{-1})_{b \in B},
$$
which corresponds to the following sequence of elements of the $B$-module $A_B$:
$$
(a \circ b^{-1})_{b \in B}.
$$
We note that for different extensions we have different embeddings (and different embeddings of the subgroup $A$).

The next lemma is crucial for our work, as it reduces the problem of solving
unimodular equations in metabelian groups to solving equations over a module.

\begin{lemma}\label{ModuleCriterion}
Let $G$ be an extension of an abelian group $A$ by an abelian group $B$.
Adopt the additive notation for $A$ and introduce the structure
of a right $B$-module on $A$:
$a \circ b : =g_b^{-1} a g_b$, where $g_b$ is any element of the preimage of
$b$ under the fixed homomorphism $G \to B$.

Then:
\begin{enumerate}
\item The equation
$$
x^{k_1 g_1} x^{k_2 g_2}\cdot \ldots \cdot x^{k_m g_m} = a,
$$
where $a \in A$ and $k_1 + \ldots + k_m = 1$,
has a solution in $G$
if and only if
the equation
$$
x
\circ
\left(
k_1 b_1 + \ldots + k_m b_m
\right)
=
a,
$$
over $A_B$,
where $g_i \mapsto b_i$ under the homomorphism $G \to B$,
has a solution in $A_B$.
\item The equation
$$
x^{k_1 g_1} x^{k_2 g_2}\cdot \ldots \cdot x^{k_m g_m} = a,
$$
over $G$,
where $a \in A$ and $k_1 + \ldots + k_m = 1$,
has a solution in a metabelian group
if and only if
the equation
$$
x
\circ
\left(
k_1 b_1 + \ldots + k_m b_m
\right)
=
a
$$
over $A_B$ has a solution in some $B$-module.
\end{enumerate}
\end{lemma}

\begin{proof}

\begin{enumerate}
\item Follows from the fact that the element
$x^{k_1 g_1} x^{k_2 g_2}\cdot \ldots \cdot x^{k_m g_m}$
of $A$ corresponds to the element
$x
\circ
\left(
k_1 b_1 + \ldots + k_m b_m
\right)$ of the $B$-module $A_B$,
as well as from the fact that the solution of the equation
$$
x^{k_1 g_1} x^{k_2 g_2}\cdot \ldots \cdot x^{k_m g_m} = a
$$
lying in $G$ has, in fact, to lie in $A$. Indeed,
if $h \in G$ is such element that
$$
h^{k_1g_1} h^{k_2 g_2}\cdot \ldots \cdot h^{k_m g_m} = a,
$$
then under taking the quotient $G \to G/A$ we have
$$
hA = aA = A,
$$
since $G/A$ is abelian
and
$k_1 + \ldots + k_m = 1$.
Therefore $h \in A$.

\item Suppose that the equation
$$
x^{k_1 g_1} x^{k_2 g_2}\cdot \ldots \cdot x^{k_m g_m} = a
$$
has a solution $\tilde x$ in some metabelian group $H \supset G$.
Since $a \in A \subset G' \subset  \tilde H'$,
the element $\tilde x$ lies in $H'$,
and we can choose
$\tilde G = \left\langle
G, H'
\right\rangle$
as a solution group.
So the solution can be found in an extension $\tilde G$ of an abelian group $K = H'$ by an abelian group
$B/\left( B \cap K \right) = \tilde G/\left\langle
A,K
\right\rangle$.
Using the conjugation action,
we can introduce the right $B/\left( B\cap K  \right)$-module structure on $K$
(like we introduced the right $B$-module structure on $A$),
which is the same as the structure of $B$-module $K_B$ in which the subgroup $B \cap K$ acts trivially.
The action of $B \cap K$ on $A_B$ is trivial as well, hence
$A_B$ can be viewed as $B/\left( B\cap K  \right)$-module as well.
At the same time for $a \in A, c \in B/\left( B \cap K \right)$ we have
$$
a\circ_{\tilde G} c = g_c^{-1} a g_c =  a\circ_G c,
$$
where $\circ_{\tilde G}$ is the action induced by conjugation in $\tilde G$ and
$\circ_G$ is the action induced by conjugation in $G$, while
$g_c \mapsto c$ under the surjective homomorphism
$G \to B/\left( B\cap K  \right)$. In other words, the structure of
$A$ as a submodule of $K_B$ coincides with the initial
$B/\left( B \cap K \right)$-module (and, thus, $B$-module) structure on $A_B$.
At the same time $\tilde x \in K$ is a solution of the equation
$$
x
\circ
\left(
k_1 b_1 + \ldots + k_m b_m
\right)
=
a,
$$
as $\tilde x \circ b_i \in K_B$ corresponds to $\tilde x^{g_i} \in K \subset \tilde G$.
So, we have a $B$-module $K_B \supset A_B$ containing a solution
$\tilde x$ of the equation
$$
x
\circ
\left(
k_1 b_1 + \ldots + k_m b_m
\right)
=
a,
$$
as needed.

Now suppose that the equation
$$
x
\circ
\left(
k_1 b_1 + \ldots + k_m b_m
\right)
=
a
$$
over the $B$-module $A$ has a solution $\tilde x$ in some $B$-module $M \supset A_B$.
Since $G$ is an extension of $A$ by $B$,
we can embed $G \hookrightarrow A \bar \wr B = A^B \leftthreetimes B$.
Remind that this embedding maps $a \in A$ as follows:
$$
a
\mapsto
( a \circ b^{-1})_{b \in B}.
$$
Now we can embed
$A^B \leftthreetimes B \hookrightarrow M^B \leftthreetimes B = M \bar \wr B$
(using the inclusion $A \subset M$ of abelian groups)
and consider the element
$\tilde y = ( \tilde x \circ b^{-1})_{b \in B}$.
In this case
$$
\tilde y^{g_i}
=
(\tilde x \circ b^{-1})_{b \in B}^{g_i}
=
(\tilde x \circ b^{-1})_{b b_i \in B}
=
(\tilde x \circ  (\tilde b b_i^{-1} )^{-1}) _{\tilde b \in B}
=
( (\tilde x \circ b_i) \circ \tilde b^{-1})_{\tilde b \in B}.
$$
Therefore,
$$
\tilde y^{k_1 g_1} \tilde y^{k_2 g_2}\cdot \ldots \cdot \tilde y^{k_m g_m}
=
( \left(\tilde x \circ (k_1b_1 + \ldots + k_m b_m)  \right) \circ \tilde b^{-1})_{\tilde b \in B}
=
(a \circ \tilde b^{-1})_{\tilde b \in B},
$$
as $\tilde x \circ (k_1b_1 + \ldots + k_m b_m) = a$ in the $B$-module $M_B$.
In other words, the equation
$$
x^{k_1 g_1} x^{k_2 g_2}\cdot \ldots \cdot x^{k_m g_m} = a
$$
has a solution $\tilde y$ in a metabelian group $M \bar \wr B$, as needed.
\end{enumerate}

\end{proof}

\section{Positive case}\label{PositiveCase}

Using the lemma stated above, we prove Theorem \ref{metabgood} and, by doing so,
we introduce a wide class of groups which can be kept metabelian
under solving any unimodular equation.
However, first we prove the following lemma on equations over modules.

\begin{lemma}\label{WreathLemma}
Consider the wreath product $D \overline \wr B$,
where $D,B$ are abelian groups and $D$ is divisible.
Consider $D^B$ as a $B$-module.
If $H\subset B$ is such subgroup that $B/H$ is $p'$-torsion free,
then every equation
$$
x \circ (k_1 b_1 + \ldots + k_m b_m) = d
$$
with $k_1 + \ldots + k_m = 1$ and $d \in \Fix(H)$ has a solution in $D^B$.
\end{lemma}

\begin{proof}
Search for a solution in the submodule $\Fix(H)$.
This submodule consists of elements
$m = (m_b)_{b \in B}$
in which $m_b = m_{bh}$ for any $b \in B, h \in H$.
Since $H$ acts trivially on this submodule,
$\Fix(H)$ is actually a $B/H$-module.
Moreover, this module is isomomorphic to
the $B/H$-module
$D^{B/H}$
(equipped with the action $(d_{\bar b})_{\bar b \in B/H} \circ \bar c = (d_{\bar b})_{\bar b\bar c \in B/H}$)
by the following isomorphism:
$$
(m_b)_{b \in B} \mapsto (m_b)_{bH \in B/H},
$$
which is well-defined as $m_{b_1} = m_{b_2}$ if $b_1H = b_2H$.
So, it suffices to find a solution of the equation
$$
y \circ (k_1 \bar b_1 + \ldots + k_m \bar b_m) = d,
$$
where $b_i \mapsto \bar b_i$ under taking the quotient $B \to B/H$,
in $D^{B/H}$.
Since $k_1 + \ldots + k_m = 1$, the element
$k_1\bar b_1 + \ldots k_m \bar b_m$ of the group algebra $\mathbb Z_p (B/H)$
is not a zero divisor \cite{M24}.

Take elements $d = (d_{\bar b})_{\bar b \in B/H}$, $y = (y_{\bar b})_{\bar b \in B/H}$. As
$$
y \circ \bar b_i
=
(y_{\bar b})_{\bar b \in B/H} \circ \bar b_i
=
(y_{\bar b})_{\bar b \bar b_i \in B/H}
=
(y_{\tilde b \bar b_i^{-1}})_{\tilde b \in B/H}
=
(y_{\bar b \bar b_i^{-1}})_{\bar b \in B/H},
$$
we have
$$
y \circ (k_1 \bar b_1 + \ldots + k_m \bar b_m)
=
(k_1 y_{\bar b \bar b_1^{-1}} + \ldots + k_m y _{\bar b \bar b_m^{-1}})_{\bar b \in B/H}.
$$
Hence, $y$ is a solution of the equation
$y \circ (k_1 \bar b_1 + \ldots + k_m \bar b_m) = d$
if and only if
the coordinates of $y$ form a solution of the system of equations
$$
\left\{
k_1 y_{\bar b \bar b_1^{-1}} + \ldots + k_m y _{\bar b \bar b_m^{-1}} = d_{\bar b}
\mid
\bar b \in B/H
\right\}
$$
in the group $D$.

This system is $p$-nonsingular, which means its left hand sides,
viewed as integer linear combinations of variables $y_{\bar b}$ modulo $p$,
are linearly independent over $\mathbb Z_p$.
Indeed, suppose that every variable $y_b$ corresponds to the element $b^{-1}$ of $B$.
Then the left hand sides of the equations of the system correspond modulo $p$ to
elements of the group algebra $\mathbb Z_p (B/H)$:
$$
k_1 y_{\bar b \bar b_1^{-1}} + \ldots + k_m y _{\bar b \bar b_m^{-1}}
\leftrightarrow
k_1 \bar b_1\bar b^{-1} + \ldots + k_m \bar b_m\bar b^{-1} .
$$
Let us notice that every such element is equal to $(k_1 \bar b_1 + \ldots + k_m \bar b_m)\bar b^{-1}$.
So, a linear combination of several left hand sides corresponds to a product
$(k_1 \bar b_1 + \ldots + k_m \bar b_m)\beta$, where $\beta \in \mathbb Z_p(B/H)$.
Thus, to find a non-trivial $\mathbb Z_p$-combination of these left hand sides,
which is equal to zero modulo $p$,
we need to find a non-trivial element $\beta \in \mathbb Z_p (B/H)$ such that
$(k_1 \bar b_1 + \ldots + k_m \bar b_m)\beta = 0$. However, $k_1 \bar b_1 + \ldots + k_m \bar b_m$ is not a zero divisor,
so such element $\beta$ does not exist.
Therefore, left hand sides of the equations of the system
$$
\left\{
k_1 y_{\bar b \bar b_1^{-1}} + \ldots + k_m y _{\bar b \bar b_m^{-1}} = d_{\bar b}
\mid
\bar b \in B/H
\right\}
$$
are linearly independent modulo $p$, as needed.

In particular, said system is nonsingular, that is why it has a solution in
the divisible abelian group $D$ (see, for example, \cite{KMR24} or \cite{M24}).
The respective element $y \in D^{B/H}$
is the needed solution of the equation
$$
y \circ (k_1 \bar b_1 + \ldots + k_m \bar b_m) = d.
$$

\end{proof}

Now we can move on to prove Theorem \ref{metabgood}.
Recall its statement.

\RestateMetabGood*

\begin{proof}
By Shmel'kin's theorem \cite{Sh67}, any unimodular equation over $B$
has a solution in $B$, hence any unimodular equation,
after a fitting substitution,
can be assumed to be of form
$x^{k_1 g_1} x^{k_2 g_2}\cdot \ldots \cdot x^{k_m g_m} = a$,
where $k_1+k_2+\ldots+k_m=1$, $g_i \in G$, $a\in A$.

Embed $G \hookrightarrow A \; \bar\wr\, B$ by Kaloujnine-Krasner theorem \cite{KK51},
then embed $A \; \bar\wr\, B$ into $\hat A \; \bar\wr\, B$, where $\hat A$ is the divisible hull of $A$.
Consider the abelian subgroup $M : = \hat A^B$.
By virtue of Lemma \ref{ModuleCriterion}, it suffices to show that the equation
$$
x \circ (k_1 b_1 + \ldots + k_m b_m) = a,
$$
where $g_i \mapsto b_i$ under the homomorphism $G \to B$,
has a solution in the module $M_B$.
Since $a \in A \subset \sum\limits_{i\in I}
\Fix \left(
H_i
\right)$,
we have
$$
a = a_{i_1} + \ldots + a_{i_n},
$$
where $a_i \in \Fix(H_i)$,
therefore it is enough to consider only equations of the form
$$
x \circ (k_1 b_1 + \ldots + k_m b_m) = a,
$$
where $a \in \Fix(H_i)$ for some $i \in I$.
Such equations have solutions in $M_B$ by Lemma \ref{WreathLemma},
as for each $i \in I$ the quotient group $B/H_i$ is $p_i'$-torsion free.

\end{proof}

As an application of Theorem \ref{metabgood},
we present the following result.

\begin{coroll}
Any unimodular equation over any group $G$ of order
$p^2 q^2$ (where $p,q$ are distinct primes)
has a solution in a metabelian group.
\end{coroll}

\begin{proof}
We note that by the classification of groups of orders $p^2q^2\neq 36$
\cite{Hey40}, as well as by the fact that a group of order
$36$ has a normal Sylow (either $2$- or $3$-)subgroup \cite{Isa08},
all groups of order $p^2q^2$ are metabelian.

Consider the maximal abelian subgroup $M\subset G$
containing $G'$.
This subgroup can not have order $p$, as then the quotient group $G/M$ also has an element $g$ of order $p$,
and since the cyclic group of prime order $p$ can act on itself only trivially,
the action of $g$ on $M$ is trivial as well, hence there is an abelian subgroup in $G$
which is larger than $M$.
By a similar argument,
$M$ can not have order $q$.

If the order of $M$ is divisible by either $p^2$ or $q^2$,
then $G$ is an extension of an abelian group by
an abelian $q$-(or $p$-)group,
and unimodular equations over such groups always have solutions in metabelian groups.

The remaining case is when $M$ has order $pq$.
Then we have an action of
$\langle b \rangle_p \times \langle c \rangle _q$
on $\mathbb Z_p \oplus \mathbb Z_q$.
We note that $\langle b \rangle_p$
acts on $\mathbb Z_p$ trivially, thus
$\mathbb Z_p \subseteq \Fix (\langle b \rangle_p)$
Analogously, $\mathbb Z_q \subseteq \Fix (\langle c \rangle_q)$.
In the result we have $M = \Fix(\langle b \rangle_p) + \Fix(\langle c \rangle_q)$,
which is the condition of Theorem \ref{metabgood}.

\end{proof}

\begin{example}
For example, any unimodular equation over a group of order
$2^2 \cdot 3^2 = 36$,
$2^2 \cdot 5^2 = 100$,
or 
$7^2 \cdot 13^2 = 8281$
has a solution in a metabelian group.
\end{example}

\section{Negative case}\label{NegativeCase}

Now we discuss metabelian groups which
stop being metabelian after solving certain unimodular equations.

\RestateMetabBad*

\begin{proof}

By Lemma \ref{ModuleCriterion}
it suffices to obtain the equiaton
$$
x \circ (k_1b_1 + \ldots + k_mb_m) = a
$$
with $k_1 + \ldots + k_m = 1$
over the module $A_B$ which has no solutions in any larger $B$-module.
Indeed, then the equation
$$
x^{k_1g_1} \cdot \ldots \cdot x^{k_mg_m} = a,
$$
over $G$,
where $g_i \mapsto b_i$ under the homomorphism $G \to B$,
is unimodular an has no solutions in metabelian groups, as needed.

To construct such equation, take $a \notin \Fix(b_i) + \Fix (b_j)$,
Note that for this element we have
$$
a \circ (1-b_i)(1-b_j) \neq 0.
$$
Indeed, suppose that this is not true. Then
$a \circ (1-b_i) \in \Fix(b_j)$. The same is true for $a \circ (b_i - b_i^2),
a \circ (b_i^2 - b_i^3), \ldots$. Hence we also have $a \circ (1 - b_i^2), a \circ (1 - b_i^3) , \ldots \in \Fix(b_j)$.
Then we have $a \circ (1 - b_i + 1 - b_i^2 + \ldots + 1 - b_i^{n_i - 1}) \in \Fix(b_j)$,
where $n_i$ is the order of $b_i$.
In other words,
$$
n_i a - a \circ (1 + b_i + b_i^2 + \ldots + b_i^{n_i - 1}) \in \Fix(b_j).
$$
At the same time it is easy to see that $a \circ (1 + b_i + b_i^2 + \ldots + b_i^{n_i - 1}) \in \Fix (b_i)$,
therefore we have
$$
n_i a \in \Fix(b_i) + \Fix(b_j).
$$
Similraly,
$$
n_j a \in \Fix(b_i) + \Fix(b_j),
$$
where $n_j$ is the order of $b_j$.
As $n_i$ and $n_j$ are the powers of distinct prime numbers, they are coprime and
there are such numbers $k_i, k_j \in \mathbb Z$
that $k_i n_i + k_j n_j = 1$.
This means $a = k_i \cdot n_i a + k_j \cdot n_j a$, hence
$$
a \in \Fix(b_i) + \Fix(b_j),
$$
which contradicts the choice of $a$.

Now consider the elements
$s_i := 1 + b_i + b_i^2 + \ldots b_i^{n_i - 1}$
and
$s_j := 1 + b_j + \ldots + b_j^{n_j - 1}$.
As $k_i n_i + k_j n_j = 1$, the sum of coefficients in $k_is_i + k_j s_j$ is $1$.
Consider the equation
$$
x \circ (k_i s_i + k_j s_j) = a.
$$
Assume that it has a solution $\tilde x$ in a $B$-module $M_B$.
Then
$$
\tilde x \circ (k_i s_i + k_j s_j)(1-b_i)(1-b_j) = a \circ (1-b_i)(1-b_j).
$$
As $s_i (1-b_i) = 0 = s_j(1-b_j)$,
we get
$$
0 = a\circ (1-b_i)(1-b_j) \neq 0.
$$
\if 0
Act on both sides of the equation
$$
\tilde x \circ (k_i s_i + k_j s_j) = a
$$
by the element $(1-b_i)(1-b_j)$.
As $s_i (1-b_i) = 0 = s_j(1-b_j)$,
we get $0$ in the left hand side.
In the right hand side, however, we get $a \circ (1-b_i)(1-b_j) \neq 0$.
\fi
We arrive at a contradiction, hence the assumption of having a solution of the equation is false,
so the considered equation has no solution in $B$-modules,
as needed.

\end{proof}

Using this result, we can construct various families of metabelian groups
which cease to be metabelian after solving certain unimodular equations.

\begin{coroll}
For any two prime numbers $p \neq q$
there exists a metabelian $\{p,q\}$-group
over which there is a unimodular equation
which has no solutions in metabelian groups.
Moreover,
the order of such group can be chosen to be
non-divisible by $p^2$
as well as it can be chosen to
be non-divisible by $q^2$.
\end{coroll}

\begin{proof}
Consider the wreath product
$G = \mathbb Z_p \wr \left(
\langle b \rangle_p \times \langle c \rangle_q
\right)$.
It has order $p^{pq+1}q$.

Consider the wreath base as a vector space
$(\mathbb Z_p)^{pq}$.
The subspace $\Fix (c)$ consists of  vectors which are fixed with respect to the cyclic shift of coordinates
by $p$ positions.
Hence such vectors are defined by $q$ coordinates, therefore the dimension of $\Fix (c)$ is $q$.
Similarly, the dimension of $\Fix(b)$ is $p$.
Thus, the dimension of $\Fix(b) + \Fix(c)$
is not greater than $p+q$.

Now note that $pq > p+q$ for distinct prime numbers
$p,q$.
Indeed, $(p-1)(q-1) > 1$, so
$pq-p-q+1>1$, and $pq>p+q$.
Thus, the dimension of the wreath base is greater than the dimension of $\Fix(b) + \Fix(c)$,
which sends us to the conditions of Theorem \ref{metabbad}.

The group of order $pq^{pq+1}$ is constructed likewise.

\end{proof}

\begin{coroll}
For any odd prime number $q$
there exists a metabelian group of order $2 q^3$,
over which there is a unimodular equation which has no
solutions in metabelian groups.
\end{coroll}

\begin{proof}

Take
$
G =
\mathbb Z_{q^2}
\leftthreetimes
\left(
\langle b \rangle_2
\times
\langle c \rangle_q
\right)$.
Let $b$ and $c$ act on $\mathbb Z_{q^2}$ as follows:
$b$ multiplies the elements of $\mathbb Z_{q^2}$ by $-1$
and $c$ multiplies them by $q+1$.
Note that $c^n$ then multiplies by
$(q+1)^n = 1 + nq + q^2(\ldots) = 1 + nq \mod q^2$.
Therefore $c$ indeed acts by an automorphism of order $q$. 

Consider fixed points of elements
$b$ and $c$.
The only fixed point of $b$ is $0$.
The fixed points of $c$ are such elements of $\mathbb Z_{q^2}$ that
remain the same under multiplication by $q+1$.
In other words, such elements multiplied by $q$ equal $0$.
So, $\Fix(c) = q \mathbb Z_{q^2}$.

As a result, we have $\Fix(b) + \Fix(c) = q \mathbb Z_{q^2} \neq \mathbb Z_{q^2}$,
so $G$ satisfies the conditions of Theorem \ref{metabbad}.

\end{proof}

\begin{example}
An example of such group is
$\mathbb Z_{25}
\leftthreetimes
\langle b \rangle_{10}$,
where the action of $b$ is multiplication by $9$.
Then $b^2$ multiplies by $81 \equiv 6$ modulo $25$ and
$b^5$ multiplies by $36 \cdot 9 \equiv 99 \equiv -1$
modulo $25$.

Another example is the group
$\mathbb Z_{9}
\leftthreetimes
\langle b \rangle_6$
of order $54$,
where the action of $b$ is multiplication by $2$.
In this case $b^2$ multiplies by $4$
and $b^3$ multiplies by $8 \equiv-1$ modulo $9$.
\end{example}

The statement of the last corollary can be generalized, although
we note that the following generalization uses groups of somewhat other form.

\begin{coroll}
Let $p,q$ be such prime numbers that $p \mid (q-1)$.
Then there is a metabelian group of order
$p q^3$, over which there is a unimodular equation with no solutions in metabelian groups.
\end{coroll}

\begin{proof}
As $p \mid (q-1)$, the field $\mathbb Z_q$
has a $p$-th root of unity.
Denote such root by $k$.
Consider the group
$$
\left(
\mathbb Z_q \oplus \mathbb Z_q
\right)
\leftthreetimes
\langle
C_1
,
C_2
\rangle,
$$
where
$C_1 = \begin{pmatrix}
1 & 1 \\
0 & 1
\end{pmatrix}$,
and
$C_2 = \begin{pmatrix}
k & 0 \\
0 & k
\end{pmatrix}$ are
matrices over the field $\mathbb Z_q$
with respective actions on the vector space
$\mathbb Z_q \oplus \mathbb Z_q$,
presented as a column space over $\mathbb Z_q$:
$$
C_1 \cdot
\begin{pmatrix}
a_1 \\
a_2 \\
\end{pmatrix}
\cdot C_1^{-1} =
\begin{pmatrix}
a_1 + a_2 \\
a_2 \\
\end{pmatrix},
$$
$$
C_2 \cdot
\begin{pmatrix}
a_1 \\
a_2 \\
\end{pmatrix}
\cdot C_2^{-1} = 
\begin{pmatrix}
ka_1 \\
ka_2 \\
\end{pmatrix}.
$$

Note that
$\Fix(C_2) = \{0\}$,
whereas
$\Fix(C_1) = \left\{ \begin{pmatrix}
l \\
0
\end{pmatrix} \mid
l \in \mathbb Z_q \right\}$.
Hence, we get that $\mathbb Z_q \oplus \mathbb Z_q \neq \Fix(C_1) + \Fix(C_2)$,
therefore the conditions  of Theorem \ref{metabbad} are satisfied.

\end{proof}

\begin{example}
An example here is the group $\left(
\mathbb Z_3 \oplus \mathbb Z_3
\right)
\leftthreetimes
\langle
C_1,
C_2
\rangle$
with the matrices
$C_1 = \begin{pmatrix}
1 & 1 \\
0 & 1
\end{pmatrix}$
and
$C_2 = \begin{pmatrix}
-1 & 0 \\
0 & -1
\end{pmatrix}$ ($C_2$ has order $2$).
This group has order $2\cdot 3^3 = 54$.

Another example here is the group
$\left(
\mathbb Z_7 \oplus \mathbb Z_7
\right)
\leftthreetimes
\langle
C_1,
C_2
\rangle$
with the matrices
$C_1 = \begin{pmatrix}
1 & 1 \\
0 & 1
\end{pmatrix}$
and
$C_2 = \begin{pmatrix}
2 & 0 \\
0 & 2
\end{pmatrix}$ ($C_2$ has order $3$).
This group has order $3 \cdot 7^3 = 1029$.
\end{example}

\section{Classification in a particular case}\label{PartialCriterion}

The following theorem gives a complete description of groups
that can be kept metabelian after solving any unimodular equation
in the case where the torsion subgroup of $B$ is a finite $\{p,q\}$-group.

\RestateCriterion*

\begin{proof}
Suppose that $A = \Fix(B_p) + \Fix(B_q)$.
Then $G$ satisfies the conditions of Theorem
\ref{metabgood}, therefore any unimodular equation over
$G$ has a solution in a metabelian group
(moreover, the solution group can be chosen to be the same for all such equations).

Now suppose that $A \ni a \notin \Fix(B_p) + \Fix(B_q)$.
We prove that $a \circ (1-B_p)(1-B_q)a \neq 0$.
Indeed, assume that $a \circ (1-B_p)(1-B_q)=0$.
Then $a \circ (p_l-z_p)(1-B_q) = 0$,
where $z_p = \sum\limits_{b_p \in B_p} b_p$.
This means that $a \circ (p^l - z_p) \in \Fix(B_q)$.
Let us note that, on the other hand, $a \circ z_p \in \Fix(B_p)$.
As a result we have $p^la \in \Fix(B_p) + \Fix(B_q)$.
Similarly, we get that $q^r a \in \Fix(B_p) + \Fix(B_q)$.
As $p^l$ and $q^r$
are coprime. we get that
$a \in \Fix(B_p) + \Fix(B_q)$, which contradicts the choice of $a$.

Therefore, $a \circ (1-B_p)(1-B_q) \neq 0$.
It means that there are elements $b_p \in B_p, b_q \in B_q$
such that
$a \circ (1-b_p)(1-b_q) \neq 0$.
In particular, $a \notin \Fix(b_p) + \Fix(b_q)$,
which brings us to the conditions of Theorem \ref{metabbad}.
Thus, there is a unimodular equation over
$G$ which has no solutions in metabelian groups.

\end{proof}

\bibliography{biblioeng}

\end{document}